\documentclass[11pt,a4paper]{article}
\usepackage[T1]{fontenc}
\usepackage{lmodern}
\usepackage{amsmath,amssymb,amsthm,mathtools}
\usepackage[margin=28mm]{geometry}
\usepackage{microtype}
\usepackage{xcolor}
\usepackage[hidelinks]{hyperref}
\hypersetup{pdftitle={The sharp quantitative Petty projection inequality},pdfauthor={Youjiang Lin and Yuchi Wu},pdfsubject={Research manuscript},pdfkeywords={Petty projection inequality, affine asymmetry, stability}}
\numberwithin{equation}{section}
\newtheorem{theorem}{Theorem}[section]
\newtheorem{proposition}[theorem]{Proposition}
\newtheorem{lemma}[theorem]{Lemma}
\newtheorem{corollary}[theorem]{Corollary}
\theoremstyle{remark}

\newcommand{\R}{\mathbb R}
\newcommand{\Sph}{\mathbb S^{n-1}}
\newcommand{\K}{\mathcal K^n}
\newcommand{\Harm}{\mathcal H}
\newcommand{\F}{\mathcal F}

\newcommand{\Q}{\mathcal Q}
\newcommand{\dd}{\,d}
\newcommand{\avg}[1]{\left\langle #1\right\rangle}
\newcommand{\norm}[1]{\left\lVert #1\right\rVert}

\DeclareMathOperator{\SL}{SL}
\DeclareMathOperator{\GL}{GL}
\DeclareMathOperator{\tr}{tr}
\DeclareMathOperator{\sgn}{sgn}

\allowdisplaybreaks[2]
\title{The sharp quantitative Petty projection inequality}
\author{Youjiang Lin \and Yuchi Wu}
\date{}

\begin{document}
\maketitle
\begin{abstract}
In \cite{Nguyen}, Nguyen conjectured that    the square-root stability rate is optimal in the affine Sobolev 
inequality for functions of bounded variation. We give an affirmative answer to this open problem for the characteristic functions of convex bodies. In other word, we establish the sharp quantitative Petty projection inequality on convex bodies. For every $n\ge2$ and every convex body $K\subset\R^n$, we prove $A(K)\le C_n\delta(K)^{1/2}$, where $A(K)$ is the affine asymmetry and $\delta(K)$ is the Petty deficit. The exponent $1/2$ is optimal.  
\end{abstract}


\section{Introduction}

The stability of sharp affine isoperimetric and Sobolev inequalities is a natural counterpart to the classical quantitative isoperimetric problem. In the Euclidean setting, the sharp estimate of Fusco, Maggi and Pratelli \cite{FuscoMaggiPratelli} bounds the normalized symmetric difference from a ball by the square root of the isoperimetric deficit. For affine inequalities, the extremal family is substantially larger, and a stability theorem must measure proximity to the whole family of ellipsoids. The optimal square-root rate in the affine Sobolev inequality was proposed by Nguyen \cite{Nguyen} in 2016. Recent advances for $p>1$ have brought the sharp affine Sobolev stability problem into renewed focus, see \cite{FanLiZhangI,FanLiZhangII}. The purpose of this paper is to establish the square-root rate in the geometric setting of the Petty projection inequality for arbitrary convex bodies.

\subsection{The geometric problem and earlier results}

Let $\K$ be the family of compact convex subsets of $\R^n$ with nonempty interior, where $n\ge2$. Write $B=B_2^n$ for the Euclidean unit ball and $\omega_j$ for the volume of the unit ball in $\R^j$. Lebesgue volume is denoted by $|\cdot|$, and $P(K)$ denotes Euclidean perimeter. The projection body $\Pi K$ has support function
\begin{equation}\label{eq:projection}
 h_{\Pi K}(v)=\frac12\int_{\Sph}|v\cdot u|\dd S_K(u),\qquad v\in\Sph,
\end{equation}
where $S_K$ is the surface area measure of $K$. By Cauchy's projection formula this is the $(n-1)$-dimensional volume of the orthogonal projection onto $v^\perp$. In particular $\Pi B=\omega_{n-1}B$. Write $\Pi^*K=(\Pi K)^*$.

The Petty projection inequality \cite{Petty,Schneider} asserts that
\begin{equation}\label{eq:petty}
 |K|^{n-1}|\Pi^*K|\le\left(\frac{\omega_n}{\omega_{n-1}}\right)^n,
\end{equation}
with equality if and only if $K$ is an ellipsoid. It is a basic affine isoperimetric inequality and underlies the affine Sobolev inequality of Zhang \cite{Zhang}. To formulate its quantitative counterpart, define the \emph{Petty deficit}
\begin{equation}\label{eq:deficit}
 \delta(K)=\frac{\omega_n|\Pi^*K|^{-1/n}}{\omega_{n-1}|K|^{(n-1)/n}}-1
\end{equation}
and the \emph{affine asymmetry}
\begin{equation}\label{eq:asym}
 A(K)=\inf\left\{\frac{|K\triangle(\phi B_r+x)|}{|K|}:
 \phi\in\SL(n),\ x\in\R^n,\ |B_r|=|K|\right\}.
\end{equation}
Here $B_r=rB$. Both functionals are invariant under invertible affine maps, as verified in Section~\ref{sec:prelim}. In particular $0\le A(K)\le2$ and $\delta(K)\ge0$.

The stability problem is to determine how the size of $A(K)$ can be controlled by $\delta(K)$, uniformly over $\K$. The early results of Ambrus and B\"or\"oczky \cite[Section~6]{AB} relate stability of the Petty inequality to stability for random simplices. In his work on the Orlicz--Petty projection inequality, B\"or\"oczky \cite[Corollary~5]{Boroczky} established the following estimate in the logarithmic Banach--Mazur distance:

\begin{equation}\label{eq:boroczky}
 |K|^{n-1}|\Pi^*K|\le
 \left(1-\gamma_n d_{\mathrm{BM}}(K,B)^{1680n}\right)
 \left(\frac{\omega_n}{\omega_{n-1}}\right)^n,
\end{equation}
where $d_{\mathrm{BM}}$ is the logarithmic Banach--Mazur distance and $\gamma_n>0$ depends only on $n$. In particular, this implies a stability bound in the metric \eqref{eq:asym} with exponent $1/(1680n)$. Indeed, in the definition of the logarithmic Banach--Mazur distance, an admissible inclusion $K-x\subset F\subset e^t(K-x)$, with $F$ an ellipsoid, gives an inscribed ellipsoid $E=x+e^{-t}F$ of volume at least $e^{-nt}|K|$. The concentric enlargement of $E$ to volume $|K|$ and $K$ both contain $E$, whence $A(K)\le2(1-e^{-nt})$. Taking the infimum over admissible $t$ gives $A(K)\le2n d_{\mathrm{BM}}(K,B)$. Thus, by \eqref{eq:boroczky}, we have
\begin{equation}\label{cnAK}
c_nA(K)\leq \delta(K)^{1/(1680n)}.
\end{equation}
For the symmetric-difference metric, the exponent $1/(1680n)$ arising from \eqref{eq:boroczky} is much smaller than the square-root exponent familiar from sharp Euclidean isoperimetric stability. It is the latter rate, in the metric \eqref{eq:asym}, that we seek to establish. 

\subsection{Connection with the affine Sobolev inequality}

Zhang's affine Sobolev inequality \cite{Zhang}, subsequently extended to $BV(\R^n)$ by Wang \cite{WangBV}, can be written as
\begin{equation}\label{eq:introaffsob}
 \mathcal E_1(f)\ge n\omega_n^{1/n}\norm{f}_{L^{n'}(\R^n)},\qquad n'=\frac{n}{n-1},
\end{equation}
where $\mathcal E_1$ is the normalized affine $L^1$ energy. Its nonzero extremizers are scalar multiples of characteristic functions of ellipsoids. For nonzero $f\in BV(\R^n)$, Nguyen \cite{Nguyen} introduced the deficit and normalized functional distance
\begin{align*}
 \delta_a(f)&=\frac{\mathcal E_1(f)}{n\omega_n^{1/n}\norm{f}_{L^{n'}(\R^n)}}-1,\\
 d_a(f,\mathcal M)&=\inf_{\substack{w\in\mathcal M\\\norm w_{L^{n'}}=\norm f_{L^{n'}}}}
 \frac{\norm{f-w}_{L^{n'}}^{n'}}{\norm f_{L^{n'}}^{n'}},
\end{align*}
where $\mathcal M=\{a\mathbf1_E:a\in\R\setminus\{0\},\ E\text{ an ellipsoid}\}$. His Theorem~1.2 gives
\[
 d_a(f,\mathcal M)\le C_n\delta_a(f)^{1/(1680n)}.
\]
Immediately after that theorem, Nguyen conjectured $1/2$ as the sharp power of the deficit, in analogy with the quantitative anisotropic Sobolev inequality of Figalli, Maggi and Pratelli \cite{FigalliMaggiPratelli}. This provides a direct motivation for our geometric stability question.

The sharp functional theory for $1<p<n$ has recently undergone substantial development. The 2026 preprints of Fan, Li and Zhang \cite{FanLiZhangI,FanLiZhangII} establish sharp gradient-type affine $p$-Sobolev stability estimates in the regimes $2\le p<n$ and $1<p<2$, respectively, with powers $p$ and $2$ of the corresponding distance on the deficit-lower-bound side. Frank, Li and Yang \cite{FrankLiYang} also obtain sharp affine Sobolev stability for $2\le p<n$, together with results for critical points; their introduction identifies the optimal exponent in Nguyen's $BV$ problem as an open question. None of these $p>1$ results directly treats the endpoint $p=1$. In particular, a proof at that endpoint must account for the nonsmooth directional energy and characteristic-function extremizers rather than smooth Sobolev bubbles. The distance in Nguyen's theorem is also different from the gradient distances used for $p>1$.

The connection of the present geometric inequality with \eqref{eq:introaffsob} is exact, not merely an analogy. For a convex body $K$, the total variation of the directional distributional derivative of $\mathbf1_K$ is $2h_{\Pi K}(u)$. Consequently the affine energy of $\mathbf1_K$ is a dimensional constant times $|\Pi^*K|^{-1/n}$. Adjusting the constant at the ball (which gives equality in \eqref{eq:introaffsob}) yields
\[
 \mathcal E_1(\mathbf1_K)=\frac{n\omega_n^{1+1/n}}{\omega_{n-1}}|\Pi^*K|^{-1/n}.
\]
Since $\norm{\mathbf1_K}_{L^{n'}}=|K|^{(n-1)/n}$, we obtain
\begin{equation}\label{eq:introendpoint}
 \delta_a(\mathbf1_K)=\delta(K),\qquad
 d_a(\mathbf1_K,\mathcal M)\le A(K).
\end{equation}
The second relation follows by restricting the comparison functions to $\mathbf1_E$ with $|E|=|K|$: for these functions the normalized $n'$th power of the $L^{n'}$ distance is exactly $|K\triangle E|/|K|$.

\subsection{Main results}

Our principal result gives the desired sharp rate for all convex bodies.

\begin{theorem}[Sharp global stability]\label{thm:main}
For every $n\ge2$ there exists a constant $C_n>0$ such that for every $K\in\K$,
\begin{equation}\label{eq:main}
 A(K)^2\le C_n\,\delta(K).
\end{equation}
Equivalently, $A(K)\le \sqrt{C_n}\,\delta(K)^{1/2}$.
\end{theorem}

 The exponent $1/2$ is optimal: for any $\alpha>1/2$, an estimate $A(K)\le C\delta(K)^\alpha$ with a constant depending only on $n$ and $\alpha$ fails even on smooth origin-symmetric convex bodies with positive curvature.
Theorem~\ref{thm:main} improves the exponent obtained from \eqref{cnAK} in the affine symmetric-difference metric to its optimal value.  By \eqref{eq:introendpoint}, it also gives the square-root estimate in Nguyen's functional distance for characteristic functions of arbitrary convex bodies:
\[
 d_a(\mathbf1_K,\mathcal M)\le A(K)\le C_n\delta_a(\mathbf1_K)^{1/2}.
\]
This proves a stronger version of the conjectured quantitative affine Sobolev inequality on characteristic functions of convex bodies. 

The proof establishes a stronger local statement. The classical nearly spherical analysis of Fuglede \cite{Fuglede} suggests studying the quadratic part of the deficit, but here affine invariance creates an additional degeneracy, and the projection operator involves an absolute-value kernel. We use the normalized spherical measure $\mu=\sigma/(n\omega_n)$, with $\sigma$ the surface measure, and the inhomogeneous $H^1$ norm associated with $\mu$. For $0\in\operatorname{int}K$, write $\rho_K(u)=\max\{r\ge0:ru\in K\}$ for the radial function. The following theorem identifies the full local deficit in a natural system of affine coordinates.

\begin{theorem}\label{thm:localintro}
There exist $\varepsilon_n>0$ and $C_n>0$ such that if $K\in\K$ satisfies
\[
 |K|=\omega_n,\qquad \int_K x\dd x=0,\qquad
 \int_K x\otimes x\dd x=\gamma_K I\quad(\gamma_K>0),
\]
and $\norm{\rho_K-1}_{W^{1,\infty}}\le\varepsilon_n$, then
\begin{equation}\label{eq:introlocal}
 \frac18\norm{\rho_K-1}_{H^1}^2\le\delta(K)\le C_n\norm{\rho_K-1}_{H^1}^2.
\end{equation}
The Sobolev norms here are taken with respect to $\mu$. 
\end{theorem}

The central difficulty is not just to compute a second variation at an ellipsoid, but to obtain a uniform quadratic estimate for arbitrary convex bodies approaching an ellipsoid. Hausdorff convergence to a ball need not entail $C^2$ convergence; sequences of polytopes are a simple example. Convexity does, however, imply convergence of radial functions to $1$ in $W^{1,\infty}$ (Lemma~\ref{lem:hausdorff}). This is precisely the topology in which we establish the nonlinear estimates.

Write $\rho_K=1+g$ and $M=\norm{g}_{W^{1,\infty}}$. The relevant linearization is the Funk-type operator
\[
 \mathcal Fg(v)=\frac1{\omega_{n-1}}\int_{\Sph\cap v^\perp}g(u)\dd\mathcal H^{n-2}(u).
\]
The first ingredient is the uniform estimate
\begin{equation}\label{eq:introprojection}
 \left\|\frac{h_{\Pi K}}{\omega_{n-1}}-1-\F g\right\|_2
 \le C_n M\norm{g}_{H^1}.
\end{equation}
The absolute value in Cauchy's projection formula is not differentiable at zero. Its nonlinear contribution is nevertheless confined to a spherical band about the equator, whose integral operator has $L^2$ norm proportional to the band width. This is why \eqref{eq:introprojection} is uniform even in the presence of high-frequency perturbations or nonsmooth boundaries.

The second ingredient is a quadratic expansion of the full Petty deficit at fixed volume:
\begin{equation}\label{eq:introQ}
 \delta(K)=\frac12\left(\norm{\nabla_Sg}_2^2-(n-1)\norm{g}_2^2
 -(n+1)\norm{\F g}_2^2\right)+O_n(M\norm{g}_{H^1}^2).
\end{equation}
Only a first-order expansion of the projection function is needed. Its mean is known exactly from the perimeter, so a second differentiation of the absolute-value kernel is unnecessary. The remainder in \eqref{eq:introQ} is small relative to the energy $\norm{g}_{H^1}^2$, not merely bounded by $O_n(M^3)$. This distinction is essential for a uniform stability estimate.

The quadratic form in \eqref{eq:introQ} is coercive modulo the affine directions: on the mean-zero space, its nullspace is exactly the sum of the degree-one and degree-two spherical harmonics. Volume, centroid and covariance normalization control the low modes to quadratic order, and a uniform spectral gap controls all higher modes in $H^1$. This gives the two-sided bound in Theorem~\ref{thm:localintro}. In particular, it controls genuinely nonsymmetric perturbations as well as symmetric ones. The global argument uses only the classical Petty equality characterization, John's ellipsoid theorem and Blaschke compactness, with no appeal to an existing quantitative Banach--Mazur or Wulff theorem. A fourth-degree harmonic perturbation then proves sharpness by testing against the entire equal-volume ellipsoid family, not just the unit ball.

Section~\ref{sec:prelim} fixes the geometric and measure-theoretic conventions. Sections~\ref{sec:projection} and \ref{sec:quadratic} establish the uniform expansions of the projection function and the deficit. Section~\ref{sec:spectral} proves the spectral estimate and Theorem~\ref{thm:localintro}. Section~\ref{sec:global} globalizes the local result, and Section~\ref{sec:sharp} proves optimality. 

\section{Notation and preliminaries}\label{sec:prelim}
All constants denoted by $c_n,C_n$ are strictly positive, depend only on the dimension, and may change from line to line. All smallness thresholds are likewise dimensional. Let $d\sigma$ denote the surface measure on $\Sph$ and put
\[
 d\mu=\frac{d\sigma}{n\omega_n},\qquad
 \avg{f}=\int_{\Sph}f\dd\mu.
\]
Thus $\mu$ is the rotation-invariant probability measure. Unless another measure is specified, $L^p$ norms on the sphere use $\mu$. We use the convention
\[
 \norm{g}_{H^1}^2=\norm{g}_2^2+\norm{\nabla_Sg}_2^2,
 \qquad \norm{g}_{W^{1,\infty}}=\norm{g}_\infty+\norm{\nabla_Sg}_\infty.
\]
Here $\nabla_S$ is the spherical gradient, interpreted weakly for Lipschitz functions, and $\Delta_S$ is the Laplace--Beltrami operator with nonpositive spectrum. Functions in $W^{1,\infty}(\Sph)$ are represented by their Lipschitz continuous representatives when evaluated on the sphere or its subspheres. We use $O_n(X)$ to denote a scalar or a quantity in the specified norm bounded by $C_n X$ in absolute value or norm.

For a convex body $K$, its support function is $h_K(z)=\sup_{x\in K}x\cdot z$, $z\in\R^n$. If $0\in\operatorname{int}K$, its polar is $K^*=\{z:x\cdot z\le1\text{ for every }x\in K\}$. The surface area measure $S_K$ is the pushforward of $\mathcal H^{n-1}$ on the regular part of $\partial K$ by its outer unit normal $\nu_K$. Convex boundaries are Lipschitz locally and have a unique outer unit normal at $\mathcal H^{n-1}$-almost every point. In particular $P(K)=S_K(\Sph)=\mathcal H^{n-1}(\partial K)$. We use the standard facts that support functions characterize inclusion and that $d_H(K,L)=\norm{h_K-h_L}_\infty$ on the sphere; see \cite{Schneider}.

\subsection{Affine invariance and normalization}
For $T\in\GL(n)$ and $x\in\R^n$, the projection-body operator satisfies
\begin{equation}\label{eq:covariance}
 \Pi(TK+x)=|\det T|\,T^{-t}\Pi K.
\end{equation}
For completeness, the transformation of the boundary  vector under $y=Tx+x_0$ is
\[
 \nu_{TK+x_0}(y)\dd\mathcal H^{n-1}(y)
 =|\det T|\,T^{-t}\nu_K(x)\dd\mathcal H^{n-1}(x)
\]
in boundary integrals. This follows from the tangential area formula: the outer normal at the image point is $T^{-t}\nu_K/|T^{-t}\nu_K|$, and the tangential Jacobian is $|\det T|\,|T^{-t}\nu_K|$. Substitution into the boundary version of \eqref{eq:projection} yields \eqref{eq:covariance}, using the homogeneous extension of the support function to $\R^n$. This proof applies at almost every regular boundary point and so requires no differentiability of curvature. Taking polars and volumes gives
\[
 |\Pi^*(TK+x)|=|\det T|^{1-n}|\Pi^*K|,
 \qquad |TK+x|=|\det T|\,|K|.
\]
This proves the affine invariance of $\delta$. The invariance of $A$ follows because every invertible affine map bijects equal-volume comparison ellipsoids and multiplies all symmetric-difference volumes by the same determinant factor. We may therefore normalize the volume to $\omega_n$. 

\subsection{Radial formulas without boundary smoothness}
Suppose $K\in\K$ contains the origin in its interior. Its radial function is
\[
 \rho_K(u)=\max\{r\ge0:ru\in K\},\qquad u\in\Sph.
\]
By the bipolar theorem, $ru\in K$ is equivalent to $rh_{K^*}(u)\le1$. Hence $\rho_K=1/h_{K^*}$. The support function of a bounded convex body is Lipschitz on the sphere, and $K^*$ contains a ball centered at the origin; thus $\rho_K$ is positive and Lipschitz. The same relation gives $\rho_{K^*}=1/h_K$. In particular, the polar-volume formula applies to $\Pi K$, which contains a ball about the origin by \eqref{eq:projection} and the nonempty interior of $K$. The polar-coordinate formula yields
\begin{equation}\label{eq:vol}
 \frac{|K|}{\omega_n}=\avg{\rho_K^n}.
\end{equation}
For two convex bodies $K,L$ containing the origin, it also yields
\begin{equation}\label{eq:symdiff}
 \frac{|K\triangle L|}{\omega_n}=
 \int_{\Sph}|\rho_K^n-\rho_L^n|\dd\mu.
\end{equation}

The radial map $X(u)=\rho_K(u)u$ is a bi-Lipschitz bijection of the sphere onto $\partial K$: its inverse is $x\mapsto x/|x|$, which is Lipschitz on the boundary since $|x|$ has a positive lower bound there. At almost every $u$, differentiating in an orthonormal tangent frame gives
\begin{equation}\label{eq:jacobian}
 J_{n-1}X(u)=\rho_K^{n-2}\sqrt{\rho_K^2+|\nabla_S\rho_K|^2}.
\end{equation}
Indeed, the Gram matrix of the differential is $\rho_K^2I+\nabla_S\rho_K\otimes\nabla_S\rho_K$ on the tangent space. A normal vector to its image is $\rho_K u-\nabla_S\rho_K$. Its scalar product with $u$ is positive, so the unit vector in this direction is the outer normal of $K$ at the regular boundary point $X(u)$. Convex boundaries are differentiable in the sense of a unique tangent plane almost everywhere; the bi-Lipschitz map preserves the relevant null sets. Multiplying the normal by the Jacobian gives the boundary area vector
\begin{equation}\label{eq:areavector}
 \nu_K(X(u))J_{n-1}X(u)
 =\rho_K^{n-1}u-\rho_K^{n-2}\nabla_S\rho_K.
\end{equation}
The Lipschitz area formula (see \cite{EvansGariepy}) now gives both
\begin{equation}\label{eq:perimeter}
 \frac{P(K)}{n\omega_n}=\int_{\Sph}\rho_K^{n-1}
 \sqrt{1+\frac{|\nabla_S\rho_K|^2}{\rho_K^2}}\dd\mu
\end{equation}
and, from \eqref{eq:projection},
\begin{equation}\label{eq:radialprojection}
 h_{\Pi K}(v)=\frac12\int_{\Sph}
 \left|v\cdot\left(\rho_K^{n-1}u-\rho_K^{n-2}\nabla_S\rho_K\right)\right|\dd\sigma(u).
\end{equation}
These formulas hold in particular for nonsmooth convex bodies and polytopes. The orientation of the normal vector is indeed outward: at a regular point $X(u)$ the outer normal has positive scalar product with $X(u)$, since $K$ contains a ball about the origin. No differentiability of the curvature measure is required.

\section{A uniform expansion of the projection function}\label{sec:projection}
Define the normalized projection function and the Funk-type operator by
\begin{align}
 b_K(v)&=\frac{h_{\Pi K}(v)}{\omega_{n-1}},\label{eq:b}\\
 \F f(v)&=\frac1{\omega_{n-1}}
 \int_{\Sph\cap v^\perp} f(u)\dd\mathcal H^{n-2}(u).
 \label{eq:funk}
\end{align}
 Since the equator has measure $(n-1)\omega_{n-1}$, $\F1=n-1$. When $n=2$ the equator consists of two points, and $\mathcal H^0$ is counting measure.

For continuous $f$, rotation invariance of the incidence measure on pairs $(v,u)$ with $v\cdot u=0$ implies
\begin{equation}\label{eq:funkmean}
 \avg{\F f}=(n-1)\avg{f}.
\end{equation}
In \eqref{eq:funk}, Cauchy--Schwarz on the equator gives $|\F f|^2\le (n-1)\F(|f|^2)$. Integrating and using \eqref{eq:funkmean}, we obtain
\begin{equation}\label{eq:funkbound}
 \norm{\F f}_2\le(n-1)\norm{f}_2.
\end{equation}
Consequently $\F$ extends uniquely to a bounded operator on $L^2(\mu)$. Equality in the operator-norm bound is attained by constant functions. In particular, its use on the Lipschitz radial perturbations below agrees with the equatorial integral of their continuous representatives.

\begin{lemma}[Spherical narrow-band estimate]\label{lem:band}
For $0<s\le1/2$, define
\[
 T_s f(v)=\int_{\{u\in\Sph:|u\cdot v|\le s\}} f(u)\dd\sigma(u).
\]
With $m_s=\sigma\{u:|u\cdot v|\le s\}$ (independent of $v$),
\[
 \norm{T_s}_{L^2\to L^2}=m_s\le C_ns.
\]
In particular, $\norm{T_s f}_2\le C_ns\norm f_2$ for every $f\in L^2(\mu)$.
\end{lemma}
\begin{proof}
The measure of the integration band does not depend on its pole and is
\[
 m_s=\sigma\{u:|u\cdot v|\le s\}
 =|\mathbb S^{n-2}|\int_{-s}^{s}(1-t^2)^{(n-3)/2}\dd t\le C_ns.
\]
 Cauchy--Schwarz with respect to $\sigma$ gives
\[
 |T_sf(v)|^2\le m_s\int_{|u\cdot v|\le s}|f(u)|^2\dd\sigma(u).
\]
Integrating with respect to $\mu(v)$ and using Tonelli's theorem, the measure of the band in the $v$ variable equals $m_s/(n\omega_n)$ for every fixed $u$. Thus
\[
 \norm{T_sf}_2^2\le \frac{m_s^2}{n\omega_n}
 \int_{\Sph}|f(u)|^2\dd\sigma(u)=m_s^2\norm{f}_2^2.
\]
Since $T_s1=m_s$, the norm bound is an equality. This proves the lemma.
\end{proof}

\begin{lemma}\label{lem:project}
Let $K\in\K$ contain the origin in its interior, and set $\rho_K=1+g$ and $M=\norm{g}_{W^{1,\infty}}$. If $M\le\varepsilon_n$ for a sufficiently small dimensional constant, then
\begin{equation}\label{eq:projexpand}
 b_K=1+\F g+R_g,
 \qquad \norm{R_g}_2\le C_nM\norm{g}_{H^1}.
\end{equation}
In addition, $\norm{b_K-1}_\infty\le C_nM$.
\end{lemma}
\begin{proof}
\emph{Step 1: expansion of the normal vector.} For fixed $v\in\Sph$ put $t=v\cdot u$ and
\[
 a=(n-1)g(u)t-v\cdot\nabla_Sg(u).
\]

\begin{equation}
{\color{red}h_{\Pi K}(v)=\frac12\int_{\Sph} 
\left|v\cdot\left(\rho_K^{n-1}u-\rho_K^{n-2}\nabla_S\rho_K\right)\right|\dd\sigma(u).}
\end{equation}
Expanding the two powers of $\rho_K$ in \eqref{eq:radialprojection}, the argument inside the absolute value is $t+a+e$, with
\begin{equation}\label{eq:e}
 |e|\le C_n\bigl(g^2+|g||\nabla_Sg|\bigr)
\end{equation}
for almost every $u$, uniformly in $v$. This estimate is just Taylor's theorem for $(1+g)^{n-1}$ and the mean-value theorem for $(1+g)^{n-2}$; the latter term vanishes if $n=2$. After integration, \eqref{eq:e} implies an $L^2(\mu)$ error bounded by $C_n M\norm{g}_{H^1}$. 

\emph{Step 2: the contribution of the absolute-value kernel.} Define
\[
 r(t,a)=|t+a|-|t|-\sgn(t)a,
\]
where $\sgn(0)=0$. For real $t,a$ one has
\begin{equation}\label{eq:r}
 0\le r(t,a)\le 2|a|\,\mathbf 1_{\{|t|\le|a|\}}.
\end{equation}

Assume $(n-1)M\le1/2$. On the set where $|t|\le|a|$, the definition of $a$ shows that
\[
 |t|\le\tfrac12|t|+|v\cdot\nabla_S g|,
 \qquad |a|\leq \frac{1}{2}|t|+|v\cdot\nabla_Sg|\le2|v\cdot\nabla_S g|.
\]
Hence $|t|\le2M$, and \eqref{eq:r} gives
\begin{equation}\label{eq:rband}
 0\le r(t,a)\le4|\nabla_Sg(u)|\,\mathbf 1_{\{|v\cdot u|\le2M\}}.
\end{equation}

\textcolor{red}{For $0<s\le1/2$, define
\[
 T_s f(v)=\int_{\{u\in\Sph:|u\cdot v|\le s\}} f(u)\dd\sigma(u).
\]
With $m_s=\sigma\{u:|u\cdot v|\le s\}$ (independent of $v$),
\[
 \norm{T_s}_{L^2\to L^2}=m_s\le C_ns.
\]
In particular, $\norm{T_s f}_2\le C_ns\norm f_2$ for every $f\in L^2(\mu)$.}

When $M>0$ and $2M\le1/2$, Lemma~\ref{lem:band} with $s=2M$ yields
\begin{equation}\label{eq:remainderband}
 \left\|\int_{\Sph}r(t,a)\dd\sigma(u)\right\|_2
 \le C_nM\norm{\nabla_Sg}_2.
\end{equation}
For $M=0$ the same statement holds trivially.

\emph{Step 3: identification of the linear term.}
It remains to identify the linear term.
Since $\nabla_St=v-tu$ and $\nabla_Sg$ is tangential
to the sphere, we have
$v\cdot\nabla_Sg=\nabla_St\cdot\nabla_Sg$
almost everywhere.
Moreover, $|\nabla_St|^2=1-t^2$, so that
$|\nabla_St|=1$ on the equator $\{t=0\}$.
On the hemisphere $H_+=\{t>0\}$, the outward unit
conormal along the equator is $-\nabla_St$,
whereas on $H_-=\{t<0\}$ it is $\nabla_St$.
Since $g$ is Lipschitz and $t$ is smooth,
the tangential vector field $g\nabla_St$ belongs to
$W^{1,\infty}$ on each hemisphere.
Applying the weak divergence theorem to
$g\nabla_St$ on the two hemispheres and using
$\Delta_St=-(n-1)t$, we obtain
\begin{align*}
 -\int_{H_+}\nabla_St\cdot\nabla_Sg\dd\sigma
 &=-(n-1)\int_{H_+}tg\dd\sigma
   +\int_{\{t=0\}}g\dd\mathcal H^{n-2},\\
 \int_{H_-}\nabla_St\cdot\nabla_Sg\dd\sigma
 &=(n-1)\int_{H_-}tg\dd\sigma
   +\int_{\{t=0\}}g\dd\mathcal H^{n-2}.
\end{align*}

Adding the two identities and the remaining term $(n-1)\int g|t|\dd\sigma$ gives
\begin{equation}\label{eq:linearterm}
 \frac1{2\omega_{n-1}}\int_{\Sph}\sgn(t)a\dd\sigma=\F g(v).
\end{equation}
This computation also holds on the two semicircles if $n=2$, with endpoint contributions counted by $\mathcal H^0$.

Finally, $\int_{\Sph}|v\cdot u|\dd\sigma(u)=2\omega_{n-1}$. Combining this identity with \eqref{eq:e}, \eqref{eq:remainderband}, and \eqref{eq:linearterm} in \eqref{eq:radialprojection} proves \eqref{eq:projexpand}. The uniform bound $\norm{b_K-1}_\infty\le C_nM$ follows directly by subtracting the ball's integrand in \eqref{eq:radialprojection} and using the triangle inequality and the bounds on $g$ and $\nabla_Sg$.
\end{proof}

\section{The uniform quadratic expansion of the deficit}\label{sec:quadratic}
The first-order expansion in Lemma~\ref{lem:project} is sufficient for the nonlinear part of the Petty functional. Its mean is handled by an exact identity relating projection functions to perimeter. This avoids differentiating the absolute value twice.

\begin{lemma}[Quadratic expansion]\label{lem:quadratic}
Let $K$ satisfy the assumptions of Lemma~\ref{lem:project} and suppose additionally that $|K|=\omega_n$. Then
\begin{equation}\label{eq:quadratic}
 \delta(K)=\Q(g)+\mathcal R(g),
 \quad
 \Q(g)=\frac12\bigl(\norm{\nabla_Sg}_2^2-(n-1)\norm{g}_2^2
 -(n+1)\norm{\F g}_2^2\bigr),
\end{equation}
where
\begin{equation}\label{eq:quadrem}
 |\mathcal R(g)|\le C_nM\norm{g}_{H^1}^2.
\end{equation}
\end{lemma}
\begin{proof}
Write $D=\norm{g}_{H^1}^2$. Since $\mu$ is a probability measure, $D\le M^2$. First the volume condition and \eqref{eq:vol} imply
\[
 0=\avg{(1+g)^n-1}=n\avg{g}+\frac{n(n-1)}2\norm{g}_2^2+O_n(M\norm{g}_2^2).
\]
Thus
\begin{equation}\label{eq:mean}
 \avg{g}=-\frac{n-1}{2}\norm{g}_2^2+O_n(M\norm{g}_2^2).
\end{equation}
\emph{Step 1: perimeter and volume.} To keep track of the error in the perimeter formula \eqref{eq:perimeter}, expand its two factors separately. For $|g|\le1/2$,
\[
 (1+g)^{n-1}=1+(n-1)g+\frac{(n-1)(n-2)}2g^2+O_n(Mg^2).
\]
Put $z_P=|\nabla_Sg|^2/(1+g)^2$. Since $0\le z_P\le C_n M^2$, the expansions $\sqrt{1+z_P}=1+z_P/2+O(z_P^2)$ and $(1+g)^{-2}=1+O(|g|)$ give
\[
 \sqrt{1+\frac{|\nabla_Sg|^2}{(1+g)^2}}
 =1+\frac12|\nabla_Sg|^2+O_n\bigl(M|\nabla_Sg|^2\bigr).
\]
Here we used $M\le1$ to absorb $|\nabla_Sg|^4$. Multiplying the expansions, we obtain
\begin{align*}
 (1+g)^{n-1}\sqrt{1+\frac{|\nabla_Sg|^2}{(1+g)^2}}
 ={}&1+(n-1)g+\frac{(n-1)(n-2)}2g^2\\
 &+\frac12|\nabla_Sg|^2+e_P,
\end{align*}
where $|e_P|\le C_n M(g^2+|\nabla_Sg|^2)$ pointwise almost everywhere. Integrating and using \eqref{eq:mean} to eliminate the linear term yields
\begin{equation}\label{eq:perexpand}
 \frac{P(K)}{n\omega_n}-1
 =\frac12\left(\norm{\nabla_Sg}_2^2-(n-1)\norm{g}_2^2\right)+O_n(MD).
\end{equation}

\emph{Step 2: the mean and the negative power.} By Fubini in \eqref{eq:projection} and the identity for the integral of $|v\cdot u|$,
\begin{equation}\label{eq:bmean}
 \avg{b_K}=\frac{P(K)}{n\omega_n}.
\end{equation}
Set $h=b_K-1$. By Lemma~\ref{lem:project}, \eqref{eq:funkbound}, \eqref{eq:projexpand}, and \eqref{eq:perexpand}, we have the three estimates
\begin{equation}\label{eq:hcontrol}
 \norm{h}_\infty\le C_nM,\qquad
 \norm{h}_2^2\le C_nD,\qquad |\avg{h}|\le C_n D.
\end{equation}
The last bound is quadratic in the radial perturbation; this is where volume normalization is essential. Since $\rho_{\Pi^*K}=1/h_{\Pi K}$, the polar-coordinate volume identity gives
\[
 |\Pi^* K|=\frac{\omega_n}{\omega_{n-1}^n}\avg{b_K^{-n}}.
\]
In the normalized volume $|K|=\omega_n$, this is equivalent to the exact formula
\begin{equation}\label{eq:powermean}
 1+\delta(K)=\avg{(1+h)^{-n}}^{-1/n}.
\end{equation}
For small enough $M$, $|h|\le1/2$. Taylor's theorem applied to the inner power in \eqref{eq:powermean} gives
\begin{equation}\label{eq:inner}
 \avg{(1+h)^{-n}}=1+z,
 \quad z=-n\avg{h}+\frac{n(n+1)}2\norm{h}_2^2+O_n(MD).
\end{equation}
Indeed, the integral of the pointwise cubic remainder is at most $C_n\norm{h}_\infty\norm{h}_2^2$. By \eqref{eq:hcontrol}, $|z|\le C_nD$. Now $(1+z)^{-1/n}=1-z/n+O_n(z^2)$, so that $z^2=O_n(D^2)=O_n(MD)$ because $D\le M^2$ and $M\le1$. Consequently
\begin{equation}\label{eq:outer}
 \delta(K)=\avg{h}-\frac{n+1}{2}\norm{h}_2^2+O_n(MD).
\end{equation}

\emph{Step 3: substitution of the linear projection term.} By \eqref{eq:projexpand} and \eqref{eq:funkbound},
\begin{align*}
 \left|\norm{h}_2^2-\norm{\F g}_2^2\right|
 &\le 2\norm{\F g}_2\norm{R_g}_2+\norm{R_g}_2^2\\
 &\le C_nM D.
\end{align*}
Using \eqref{eq:perexpand} and \eqref{eq:bmean} to evaluate $\avg{h}$ in \eqref{eq:outer} proves \eqref{eq:quadratic} and \eqref{eq:quadrem}.
\end{proof}

\section{Spectral gap and moment normalization}\label{sec:spectral}
The quadratic form in Lemma~\ref{lem:quadratic} differs from the nearly spherical isoperimetric quadratic form by a negative term involving the Funk transform. We diagonalize this term and obtain a uniform $H^1$ gap on the complement of the affine modes. We then use moment normalization to control the low modes, without assuming that the body is symmetric.
\textcolor{red}{\begin{equation}
\delta(K)=\Q(g)+\mathcal R(g), 
\quad 
\Q(g)=\frac12\bigl(\norm{\nabla_Sg}_2^2-(n-1)\norm{g}_2^2 
-(n+1)\norm{\F g}_2^2\bigr),
\end{equation}}
\subsection{The spectrum of the equatorial transform}
Let $\Harm_k$ denote the space of spherical harmonics of degree $k$ and $P_k$ the $L^2(\mu)$ orthogonal projection onto it. The eigenvalues of $-\Delta_S$ are
\[
 \lambda_k=k(k+n-2),\qquad k=0,1,2,\ldots.
\]
For $g\in H^1(\Sph)$, writing $g_k=P_kg$, we have
\begin{equation}\label{eq:parseval}
 \norm{g}_2^2=\sum_{k\ge0}\norm{g_k}_2^2,
 \qquad \norm{\nabla_Sg}_2^2=\sum_{k\ge0}\lambda_k\norm{g_k}_2^2.
\end{equation}
These identities follow from the orthogonal decomposition and the spectral characterization of $H^1$.

\begin{lemma}[Funk eigenvalues]\label{lem:funk}
The operator $\F$ annihilates all odd harmonics. On $\Harm_0$ it is multiplication by $n-1$. On $\Harm_{2m}$, $m\ge1$, it is multiplication by a real number $\theta_m$ satisfying
\begin{equation}\label{eq:theta}
 \theta_1=-1,\qquad
 \theta_{m+1}=-\frac{2m+1}{2m+n-1}\theta_m,
 \qquad |\theta_m|\le1.
\end{equation}
\end{lemma}
\begin{proof}
The first two assertions follow by antipodal symmetry and the normalization in \eqref{eq:funk}. Suppose $n\ge3$ and write $\alpha=(n-2)/2$. To justify the Funk--Hecke formula for an equatorial measure, use the operators $(n-1)T_s/m_s$ from Lemma~\ref{lem:band}. In the coordinates $u=tv+\sqrt{1-t^2}w$, with $w\in\Sph\cap v^\perp$, the surface element is $(1-t^2)^{(n-3)/2}\dd t\dd\mathcal H^{n-2}(w)$. Uniform continuity of any continuous $f$ therefore gives $(n-1)T_sf/m_s\to\F f$ uniformly as $s\downarrow0$. The usual Funk--Hecke formula (see \cite{Groemer,Helgason}) gives the multiplier
\[
 (n-1)\frac{\displaystyle\int_{-s}^s
  \frac{C_k^\alpha(t)}{C_k^\alpha(1)}(1-t^2)^{(n-3)/2}\dd t}
 {\displaystyle\int_{-s}^s(1-t^2)^{(n-3)/2}\dd t}
\]
on $\Harm_k$. Taking $s\downarrow0$ on the smooth harmonics proves
\[
 \theta_m=(n-1)\frac{C_{2m}^{\alpha}(0)}{C_{2m}^{\alpha}(1)},
\]
where $C_k^{\alpha}$ is the Gegenbauer polynomial. For completeness, the values used here follow from the generating function
\[
 (1-2tz+z^2)^{-\alpha}=\sum_{k=0}^{\infty}C_k^{\alpha}(t)z^k.
\]
At $t=0$ and $t=1$, comparison with the binomial series gives
\[
 C_{2m}^{\alpha}(0)=(-1)^m\frac{(\alpha)_m}{m!},
 \qquad C_{2m}^{\alpha}(1)=\frac{(2\alpha)_{2m}}{(2m)!},
\]
where $(a)_j=a(a+1)\cdots(a+j-1)$. Taking ratios and substituting $2\alpha=n-2$ yields
\begin{align*}
 \frac{\theta_{m+1}}{\theta_m}
 &=-\frac{m+\alpha}{m+1}
 \frac{(2m+2)(2m+1)}{(2\alpha+2m)(2\alpha+2m+1)}\\
 &=-\frac{2m+1}{2m+n-1}.
\end{align*}
The case $m=1$ follows from $C_2^{\alpha}(0)=-\alpha$ and $C_2^{\alpha}(1)=\alpha(2\alpha+1)$.

When $n=2$, write $v=(\cos\varphi,\sin\varphi)$. The two equatorial points have angles $\varphi\pm\pi/2$, and $\omega_1=2$. Hence $\F$ is the average of the two rotations by $\pm\pi/2$, with multiplier $\cos(k\pi/2)$ on degree $k$ Fourier modes. In particular $\theta_m=(-1)^m$, which is precisely \eqref{eq:theta} for $n=2$. In either case, the recurrence proves $|\theta_m|\le1$.
\end{proof}

\subsection{Uniform coercivity away from the affine modes}
For $g\in H^1(\Sph)$ set $g_k=P_kg$ and $g_{\ge3}=\sum_{k\ge3}g_k$. The $L^2$-boundedness of $\F$ and the spectral characterization \eqref{eq:parseval} allow all of the following sums to be obtained first for finite harmonic expansions and then by convergence in $H^1$.

\begin{lemma}[Spectral gap]\label{lem:gap}
For every $g\in H^1(\Sph)$ the quadratic form of Lemma~\ref{lem:quadratic} satisfies
\begin{equation}\label{eq:gap}
 \Q(g)\ge -\frac{n^2(n-1)}2\norm{g_0}_2^2+\frac14\norm{g_{\ge3}}_{H^1}^2.
\end{equation}
Its restriction to the mean-zero subspace is nonnegative, with null space exactly $\Harm_1\oplus\Harm_2$.
\end{lemma}

\begin{proof}
For $m\ge1$, let $\beta_m=\lambda_{2m}-(n-1)=(2m-1)(2m+n-1)$. By Lemma~\ref{lem:funk},
\begin{align}\label{eq:spectral}
 \Q(g)={}&-a_n\norm{g_0}_2^2+
 \frac12\sum_{m\ge1}\bigl(\beta_m-(n+1)\theta_m^2\bigr)\norm{g_{2m}}_2^2\notag\\
 &+\frac12\sum_{\substack{k\ge1\\k\ \mathrm{odd}}}\bigl(\lambda_k-(n-1)\bigr)\norm{g_k}_2^2,
\end{align}
where $a_n=((n-1)+(n+1)(n-1)^2)/2=n^2(n-1)/2$. The coefficient at degree one vanishes because $\lambda_1=n-1$. At degree two, $\beta_1=n+1$ and $\theta_1=-1$, so its coefficient also vanishes. These modes correspond to translations and infinitesimal volume-preserving linear changes of a ball. The negative constant term is harmless under the volume constraint, as quantified below.

For even degree $2m\ge4$, use $|\theta_m|\le1$ and $\beta_m\ge3(n+3)$ to obtain
\[
 \beta_m-(n+1)\theta_m^2\ge\beta_m-(n+1)\ge\frac23\beta_m.
\]
Since $\lambda_{2m}\ge4(n+2)$, we also have
\[
 \frac{\beta_m}{1+\lambda_{2m}}=1-\frac{n}{1+\lambda_{2m}}\ge\frac34.
\]
It follows that the coefficient of $\norm{g_{2m}}_2^2$ in \eqref{eq:spectral} is at least $(1+\lambda_{2m})/4$. For odd degree $k\ge3$, the Funk term vanishes and
\[
 \frac{\lambda_k-(n-1)}{1+\lambda_k}
 =1-\frac{n}{1+\lambda_k}\ge1-\frac{n}{3n+4}\ge\frac23.
\]
Thus the coefficient in this case is at least $(1+\lambda_k)/3$. Summing the estimates and using \eqref{eq:parseval} proves \eqref{eq:gap}. 
\end{proof}

\subsection{Moment coordinates and the low modes}
For an arbitrary convex body $K$ we impose the conditions
\begin{equation}\label{eq:momentnorm}
 |K|=\omega_n,\qquad \int_Kx\dd x=0,\qquad
 \int_K x\otimes x\dd x=\gamma_K I\quad(\gamma_K>0).
\end{equation}
They correspond respectively to scale, translation, and volume-preserving ellipsoidal deformations. They can be achieved simultaneously by an affine change of coordinates; the construction and its continuity near the ball are detailed in Section~\ref{sec:global}. In particular, a body in these coordinates contains zero in its interior, since its centroid is zero.

\begin{lemma}[Low-mode bounds]\label{lem:moments}
Let $K\in\K$ satisfy \eqref{eq:momentnorm} and write $\rho_K=1+g$ with $\norm{g}_\infty\le1/2$. Then
\begin{equation}\label{eq:lowmode}
 \sum_{k=0}^2\norm{P_kg}_2\le C_n\norm{g}_2^2.
\end{equation}
\end{lemma}
\begin{proof}
The volume constraint gives $|\avg{g}|\le C_n\avg{g^2}$ by a first-order Taylor expansion with uniform quadratic remainder (see \eqref{eq:mean}). Hence $\norm{P_0g}_2\le C_n\norm{g}_2^2$.

For $Y(u)=a\cdot u\in\Harm_1$, polar integration of the centroid condition gives
\[
 0=\int_Ka\cdot x\dd x=\frac{n\omega_n}{n+1}\avg{(1+g)^{n+1}Y}.
\]
As $\avg{Y}=0$, expansion of $(1+g)^{n+1}$ to first order yields $|\avg{gY}|\le C_n\norm{Y}_\infty\norm{g}_2^2$. Rotation invariance gives $\norm{Y}_\infty=\sqrt n\norm{Y}_2$, and taking the supremum over unit $L^2$ vectors in $\Harm_1$ proves $\norm{P_1g}_2\le C_n\norm{g}_2^2$.

Similarly, for any traceless symmetric matrix $H$, the covariance condition gives
\[
 0=\int_Kx^tHx\dd x=\frac{n\omega_n}{n+2}\avg{(1+g)^{n+2}u^tHu}.
\]
The functions $u\mapsto u^tHu$ with $\tr H=0$ span $\Harm_2$. Thus $P_2((1+g)^{n+2})=0$. Each $Y\in\Harm_2$ has zero mean, so the expansion $(1+g)^{n+2}=1+(n+2)g+O_n(g^2)$ gives
\[
 |\avg{gY}|\le C_n\norm{Y}_\infty\norm{g}_2^2.
\]
On the finite-dimensional space $\Harm_2$, $\norm{Y}_\infty\le C_n\norm{Y}_2$. Taking the same supremum as above yields $\norm{P_2g}_2\le C_n\norm{g}_2^2$. Combining the three estimates proves \eqref{eq:lowmode}.
\end{proof}

\subsection{Proof of Theorem~\ref{thm:localintro}}
Set $g=\rho_K-1$, $M=\norm{g}_{W^{1,\infty}}$ and $D=\norm{g}_{H^1}^2$. Write $g_{\le2}=P_0g+P_1g+P_2g$. By Lemma~\ref{lem:moments}, orthogonality in $H^1$, and $\norm{g}_2\le M$,
\begin{equation}\label{eq:lowenergy}
 \norm{g_{\le2}}_{H^1}^2\le C_n\norm{g}_2^4\le C_n M^2D,
 \qquad \norm{g_{\ge3}}_{H^1}^2\ge (1-C_nM^2)D.
\end{equation}
By the above equation and \eqref{eq:gap}
\begin{equation}
 \Q(g)\ge -\frac{n^2(n-1)}2\norm{g_0}_2^2+\frac14\norm{g_{\ge3}}_{H^1}^2\geq -\frac{n^2(n-1)}2C_nM^2D+\frac{1}{4}(1-C_nM^2)D.
\end{equation}
Therefore gives $\Q(g)\ge D/4-C_nM^2D$. Applying Lemma~\ref{lem:quadratic} we obtain
\[
 \delta(K)\ge\left(\frac14-C_n(M+M^2)\right)D.
\]
Choose $\varepsilon_n$ small enough so that $C_n(M+M^2)\le C_n(\varepsilon_n+\varepsilon_n^2)\le 1/8$, and also so that all preceding expansions are valid. This proves the lower bound in \eqref{eq:introlocal}. The upper bound follows from $|\Q(g)|\le C_n D$, by \eqref{eq:funkbound} and \eqref{eq:quadratic}, and $|\mathcal R(g)|\le C_n MD$ by \eqref{eq:quadrem}. This proves Theorem~\ref{thm:localintro}.

\begin{corollary}[Local affine asymmetry estimate]\label{prop:local}
Under the assumptions of Theorem~\ref{thm:localintro},
\[
 A(K)^2\le C_n\delta(K).
\]
\end{corollary}
\begin{proof}
The unit ball has the same volume as $K$. By \eqref{eq:symdiff}, the mean-value theorem, and Theorem~\ref{thm:localintro},
\begin{align*}
 A(K)&\le\frac{|K\triangle B|}{\omega_n}
 =\int_{\Sph}|(1+g)^n-1|\dd\mu\\
 &\le C_n\norm{g}_1\le C_n\norm{g}_{H^1}\le C_n\sqrt{\delta(K)}.
\end{align*}
\end{proof}

\section{From local coercivity to global stability}\label{sec:global}
We first explain why Hausdorff closeness to the ball is sufficient to enter the local neighborhood in Theorem~\ref{thm:localintro}. This point ensures that the proof covers bodies with edges or facets.

\begin{lemma}[Radial $W^{1,\infty}$ convergence from Hausdorff convergence]\label{lem:hausdorff}
Suppose $K\in\K$ satisfies $(1-\epsilon)B\subset K\subset(1+\epsilon)B$, where $0<\epsilon\le1/2$. Then
\begin{equation}\label{eq:gradientclose}
 \norm{\rho_K-1}_\infty\le\epsilon,\qquad
 \norm{\nabla_S\rho_K}_\infty\le 6\sqrt\epsilon.
\end{equation}
In particular, if $K_j\to B$ in Hausdorff distance, then for all large $j$ the origin belongs to the interior of $K_j$ and $\rho_{K_j}\to1$ in $W^{1,\infty}$.
\end{lemma}
\begin{proof}
The first inequality follows from inclusion. Polarity reverses inclusions, so
\[
 (1+\epsilon)^{-1}B\subset K^*\subset(1-\epsilon)^{-1}B.
\]
Let $h=h_{K^*}$ on the sphere. At any differentiability point $u$ of $h$, a support point $x$ in direction $u$ satisfies
\[
 x=h(u)u+\nabla_Sh(u).
\]
 Thus,
\[
 |\nabla_Sh(u)|^2=|x|^2-h(u)^2
 \le(1-\epsilon)^{-2}-(1+\epsilon)^{-2}
 =\frac{4\epsilon}{(1-\epsilon^2)^2}.
\]
The inequality holds almost everywhere because $h$ is Lipschitz. The chain rule for $\rho_K=1/h$ gives
\[
 |\nabla_S\rho_K|=\frac{|\nabla_Sh|}{h^2}
 \le 2\frac{1+\epsilon}{1-\epsilon}\sqrt\epsilon\le6\sqrt\epsilon.
\]
For Hausdorff convergence, the support functions converge uniformly, so for all large $j$ the inclusions in the lemma hold with $\epsilon_j=d_H(K_j,B)\to0$ (the case $K_j=B$ is immediate).
\end{proof}

\begin{lemma}[Moment normalization and its continuity]\label{lem:isotropic}
Every $K\in\K$ has an invertible affine image satisfying \eqref{eq:momentnorm}. If $K_j\to B$ in Hausdorff distance, these images $\widetilde K_j$ can be chosen so that $\widetilde K_j\to B$ in Hausdorff distance and $\rho_{\widetilde K_j}\to1$ in $W^{1,\infty}$.
\end{lemma}
\begin{proof}
Let $b(K)=|K|^{-1}\int_Kx\dd x$ be the centroid. It lies in the interior of $K$. Put
\[
 s=(\omega_n/|K|)^{1/n},\qquad L=s(K-b(K)),\qquad
 C=\frac1{\omega_n}\int_Lx\otimes x\dd x.
\]
Then $L$ has volume $\omega_n$ and centroid zero. The matrix $C$ is positive definite, since $L$ has nonempty interior. Let
\[
 T=(\det C)^{1/(2n)} C^{-1/2},\qquad \widetilde K=TL.
\]
We have $\det T=1$ and $TCT^t=(\det C)^{1/n}I$. Changing variables in the three moments proves \eqref{eq:momentnorm} for $\widetilde K$.

For the convergence assertion, suppose $K_j\to B$. The bodies are eventually contained in a fixed ball, and $|K_j|\to\omega_n$. Thus dominated convergence yields $b(K_j)\to0$. The scaling factors $s_j=(\omega_n/|K_j|)^{1/n}$ tend to 1, so $L_j=s_j(K_j-b(K_j))\to B$. Again by dominated convergence,
\[
 C_j=\frac1{\omega_n}\int_{L_j}x\otimes x\dd x
 \longrightarrow\frac1{\omega_n}\int_Bx\otimes x\dd x=\frac1{n+2}I.
\]
 Continuity of the inverse square root on positive definite matrices yields
\[
 T_j=(\det C_j)^{1/(2n)}C_j^{-1/2}\to I.
\] The elementary estimate by operator norm
\[
 d_H(T_jL_j,B)\le\norm{T_j}_{\mathrm{op}}d_H(L_j,B)+\norm{T_j-I}_{\mathrm{op}}
\]
then proves $\widetilde K_j\to B$. The final assertion is Lemma~\ref{lem:hausdorff}.
\end{proof}

\begin{lemma}[Small deficit forces entry into the local neighborhood]\label{lem:entry}
There exists a dimensional threshold $d_n>0$ such that every $K\in\K$ with $\delta(K)\le d_n$ has an affine image $\widetilde K$ satisfying \eqref{eq:momentnorm} and $\norm{\rho_{\widetilde K}-1}_{W^{1,\infty}}\le\varepsilon_n$, where $\varepsilon_n$ is the threshold of Theorem~\ref{thm:localintro}.
\end{lemma}
\begin{proof}
If no such threshold exists, there is a sequence $K_j$ with $\delta(K_j)\to0$ for which no affine image satisfies the stated conditions. By John's ellipsoid theorem \cite{John,Schneider}, after an affine change of coordinates we may assume that $B$ is the maximum-volume inscribed ellipsoid of each $K_j$ and
\[
 B\subset K_j\subset nB.
\]
The deficit is affine invariant, and the asserted existence of an image with the required properties is unaffected by this change of coordinates. Blaschke's selection theorem gives a subsequence converging in Hausdorff distance to a convex body $K_\infty$ with $B\subset K_\infty\subset nB$.

We verify continuity of the deficit in this compact family. Orthogonal projection preserves Hausdorff convergence, and $(n-1)$-dimensional volumes of convex bodies in a fixed hyperplane are continuous. Consequently $h_{\Pi K_j}(v)\to h_{\Pi K_\infty}(v)$ for every $v\in\Sph$. Cauchy's formula and the inclusion bounds imply
\[
 \omega_{n-1}\le h_{\Pi K_j}(v)\le n^{n-1}\omega_{n-1}.
\]
The polar-volume formula and dominated convergence show $|\Pi^*K_j|\to|\Pi^*K_\infty|$. Since ordinary volume is also continuous, $\delta(K_\infty)=0$. The equality case in \eqref{eq:petty} forces $K_\infty$ to be an ellipsoid.

In fact $K_\infty=B$. Otherwise its volume is strictly larger than $\omega_n$, since $B\subset K_\infty$ and both bodies have interior. Choose $\tau\in(0,1)$ so that $|(1-\tau)K_\infty|>\omega_n$. As $h_{K_\infty}\ge1$ and the support functions converge uniformly, for large $j$,
\[
 h_{K_j}\ge h_{K_\infty}-\tau\ge (1-\tau)h_{K_\infty}.
\]
Thus the ellipsoid $(1-\tau)K_\infty$ is contained in $K_j$ and has volume larger than its John ellipsoid $B$, a contradiction. Hence $K_j\to B$ along the subsequence. Lemma~\ref{lem:isotropic} produces affine images $\widetilde K_j$ in moment coordinates with $\rho_{\widetilde K_j}\to1$ in $W^{1,\infty}$. For all sufficiently large $j$ this contradicts the defining property of $K_j$.
\end{proof}

\begin{proof}[Proof of the estimate in Theorem~\ref{thm:main}]
For $\delta(K)\le d_n$, use Lemma~\ref{lem:entry} and Corollary~\ref{prop:local} on the resulting $\widetilde K$. By affine invariance,
\[
 A(K)^2=A(\widetilde K)^2\le C_n\delta(\widetilde K)=C_n\delta(K).
\]
For $\delta(K)>d_n$, the trivial bound $A(K)\le2$ gives $A(K)^2\le4d_n^{-1}\delta(K)$. Enlarging the dimensional constant proves \eqref{eq:main}.
\end{proof}

\section{Optimality of the square-root exponent}\label{sec:sharp}
We verify that the exponent in Theorem~\ref{thm:main} cannot be improved even for smooth symmetric perturbations. The essential point is to estimate the distance to the entire family of ellipsoids, not merely the distance to the ball.

\begin{lemma}[Small equal-volume ellipsoids near the ball]\label{lem:ellipsoidparam}
Suppose ellipsoids $E_j=x_j+T_jB$ have $|E_j|=\omega_n$, where $T_j$ is symmetric positive definite with determinant one, and $|E_j\triangle B|\to0$. Then $x_j\to0$ and $T_j\to I$. Furthermore, writing $H=T-I$ and $d=|x|+\norm H_{\mathrm F}$, whenever $d$ is sufficiently small the radial function of $E=x+TB$ satisfies
\begin{equation}\label{eq:ellrad}
 \rho_E(u)=1+x\cdot u+u^t H u+O_n(d^2),\qquad u\in\Sph,
\end{equation}
where the error is uniform on the sphere, $\norm{\cdot}_{\mathrm F}$ is the Frobenius norm, and
\begin{equation}\label{eq:ellparamcontrol}
 d\le C_n\frac{|E\triangle B|}{\omega_n}.
\end{equation}
\end{lemma}
\begin{proof}
First, $|E_j\cap B|\to\omega_n$. If $\ell_j$ is the smallest eigenvalue of $T_j$, then $E_j$ lies in a slab of width $2\ell_j$ perpendicular to a corresponding eigenvector, irrespective of its center. The intersection of this slab with $B$ has volume at most $2\omega_{n-1}\ell_j$. Thus the $\ell_j$ are bounded away from zero for all large $j$. As $\det T_j=1$, the largest eigenvalues are bounded above, and the centers are bounded because each $E_j$ meets $B$. By compactness of the bounded parameters, any subsequence has a further subsequence along which $x_j\to x$ and $T_j\to T$, with $T$ positive definite and $\det T=1$. The ellipsoids then converge in Hausdorff distance to $x+TB$. Their indicators converge almost everywhere off the boundary of this limiting ellipsoid; the symmetric-difference condition implies $x+TB=B$. Hence $x=0$ and $T=I$. Every subsequential limit is this pair, proving convergence of the original parameters.

For small $d$, the support function of $E$ is $x\cdot u+|(I+H)u|$, and its uniform distance from 1 is at most $d$. In particular $(1-d)B\subset E\subset(1+d)B$, so $0\in\operatorname{int} E$ and $\rho_E=1+s$ with $|s|\le d$. The boundary equation is
\[
 |(I+H)^{-1}((1+s)u-x)|^2=1.
\]
Using $(I+H)^{-1}=I-H+O_n(d^2)$ in operator norm, the vector inside the norm is $u+su-x-Hu+O_n(d^2)$, uniformly in $u$. Expanding the square gives $1+2s-2x\cdot u-2u^tHu+O_n(d^2)=1$. This proves \eqref{eq:ellrad} directly. By Taylor expansion of the $n$th power,
\[
 \rho_E^n-1=n(x\cdot u+u^tHu)+O_n(d^2).
\]
The map $(x,H)\mapsto [u\mapsto x\cdot u+u^tHu]$ is linear and injective on vectors and symmetric matrices: the odd part determines $x$, and the quadratic form determines $H$. Hence finite-dimensional norm equivalence gives $\norm{x\cdot u+u^tHu}_{L^1(\mu)}\ge c_nd$. From \eqref{eq:symdiff} we therefore have $|E\triangle B|/\omega_n\ge c_nd-C_nd^2$. Shrinking the parameter neighborhood to absorb the quadratic term proves \eqref{eq:ellparamcontrol}.
\end{proof}

\begin{proposition}[Sharpness]\label{prop:sharp}
For every $n\ge2$ there is a family of smooth origin-symmetric convex bodies $K_\epsilon$ with positive curvature, with $|K_\epsilon|=\omega_n$, such that as $\epsilon\downarrow0$,
\[
 c_n\epsilon\le A(K_\epsilon)\le C_n\epsilon,\qquad
 \delta(K_\epsilon)=\frac{3n(n+4)}{2(n+1)}\epsilon^2+O_n(\epsilon^3).
\]
\end{proposition}
\begin{proof}
Fix a nonzero real fourth-degree spherical harmonic $Y\in\Harm_4$, chosen with $\norm{Y}_2=1$; one can use the restriction of $x_1^4-6x_1^2x_2^2+x_2^4$ after normalization. For sufficiently small $\epsilon>0$ put
\[
 \rho_\epsilon=c_\epsilon(1+\epsilon Y),\qquad
 c_\epsilon=\avg{(1+\epsilon Y)^n}^{-1/n}.
\]
Since $\avg{Y}=0$, $c_\epsilon=1+O_n(\epsilon^2)$ and $\rho_\epsilon=1+\epsilon Y+O_n(\epsilon^2)$ in $C^2$. Here $Y$ is fixed in each dimension and all its relevant norms are bounded by constants depending on the chosen harmonic and hence on $n$. This function is the radial function of a smooth strictly convex body for small $\epsilon$: indeed, $h=1/\rho_\epsilon$ is $C^2$ close to 1, so $\nabla_S^2h+hI$ is positive definite and $h$ is the support function of a smooth positively curved convex body containing zero. Taking its polar gives the required body $K_\epsilon$, which is also smooth with positive curvature (polarity preserves this class for bodies containing zero in their interiors; see \cite{Schneider}). It is origin-symmetric since $Y$ is even, and the definition of $c_\epsilon$ fixes its volume. 

Let $K$ satisfy the assumptions of Lemma~\ref{lem:project} and suppose additionally that $|K|=\omega_n$.

Lemma~\ref{lem:quadratic} now implies
\begin{equation}\label{eq:sharpdef}
 \delta(K_\epsilon)=\epsilon^2\Q(Y)+O_n(\epsilon^3),\qquad \Q(Y)>0,
\end{equation}
Indeed, the uniform remainder is $O_n(\epsilon^3)$ since $\norm{\rho_\epsilon-1}_{W^{1,\infty}}=O_n(\epsilon)$ and its squared $H^1$ norm is $O_n(\epsilon^2)$. The form $\Q$ is continuous on $H^1$, so replacing $\rho_\epsilon-1$ by $\epsilon Y$ changes it by $O_n(\epsilon^3)$. From $\lambda_4=4(n+2)$, $\theta_2=3/(n+1)$ and $\norm{Y}_2=1$ we obtain
\[
 \Q(Y)=\frac12\left(3(n+3)-\frac9{n+1}\right)=\frac{3n(n+4)}{2(n+1)}>0.
\]
In particular the deficit is comparable to $\epsilon^2$. Also $A(K_\epsilon)\le |K_\epsilon\triangle B|/\omega_n\le C_n\epsilon$ by \eqref{eq:symdiff}.

We show that the asymmetry cannot be of smaller order than $\epsilon$. Otherwise there would exist a sequence $\epsilon_j\downarrow0$ and equal-volume ellipsoids $E_j$ such that
\begin{equation}\label{eq:sharpcontra}
 |K_{\epsilon_j}\triangle E_j|=o(\epsilon_j).
\end{equation}
 By \eqref{eq:symdiff} and the expansion of $\rho_\epsilon$, we have $|K_{\epsilon_j}\triangle B|=O_n(\epsilon_j)$. Thus $|E_j\triangle B|=O_n(\epsilon_j)$. Write $E_j=x_j+T_jB$ in the form of Lemma~\ref{lem:ellipsoidparam}. That lemma ensures $|x_j|+\norm{T_j-I}_{\mathrm F}=O_n(\epsilon_j)$ and gives the uniform expansions
\begin{align*}
\rho_{E_j}^n-1&=n(x_j\cdot u+u^t(T_j-I)u)+O_n(\epsilon_j^2),\\
 \rho_{\epsilon_j}^n-1&=n\epsilon_jY+O_n(\epsilon_j^2).
\end{align*}
Because a linear or quadratic function on the sphere is orthogonal to $Y\in\Harm_4$, it follows that
\[
 \int_{\Sph}Y(\rho_{\epsilon_j}^n-\rho_{E_j}^n)\dd\mu
 =n\epsilon_j\norm{Y}_2^2+O_n(\epsilon_j^2).
\]
On the other hand, by \eqref{eq:symdiff}, the absolute value of this integral is bounded by
\[
 \frac{\norm{Y}_\infty}{\omega_n}|K_{\epsilon_j}\triangle E_j|=o(\epsilon_j).
\]
This contradicts $\norm{Y}_2=1$. Thus $A(K_\epsilon)\ge c_n\epsilon$ for small $\epsilon$, proving the proposition. For $\alpha>1/2$, the ratio $A(K_\epsilon)/\delta(K_\epsilon)^\alpha$ is bounded below by $c_{n,\alpha}\epsilon^{1-2\alpha}$ and tends to infinity. This proves the sharpness assertion of Theorem~\ref{thm:main}.
\end{proof}


\begingroup\small
\begin{thebibliography}{99}
\setlength{\itemsep}{0.25em}
\bibitem{AB} G. Ambrus and K. J. B\"or\"oczky, Stability results for the volume of random simplices, \emph{Amer. J. Math.} \textbf{136} (2014), 833--857.
\bibitem{Boroczky} K. J. B\"or\"oczky, Stronger versions of the Orlicz--Petty projection inequality, \emph{J. Differential Geom.} \textbf{95} (2013), 215--247.
\bibitem{EvansGariepy} L. C. Evans and R. F. Gariepy, \emph{Measure Theory and Fine Properties of Functions}, revised edition, CRC Press, Boca Raton, 2015.
\bibitem{FanLiZhangI} S. Fan, G.-D. Li and J. J. Zhang, Sharp quantitative stability for the affine $p$-Sobolev inequality, Part I: The case $2\le p<n$, preprint, 2026, \href{https://arxiv.org/abs/2606.09555}{arXiv:2606.09555}.
\bibitem{FanLiZhangII} S. Fan, G.-D. Li and J. J. Zhang, Sharp quantitative stability for the affine $p$-Sobolev inequality, Part II: The case $1<p<2$, preprint, 2026, \href{https://arxiv.org/abs/2609.28215}{arXiv:2609.28215}.
\bibitem{FigalliMaggiPratelli} A. Figalli, F. Maggi and A. Pratelli, A mass transportation approach to quantitative isoperimetric inequalities, \emph{Invent. Math.} \textbf{182} (2010), 167--211.
\bibitem{FrankLiYang} R. L. Frank, Y. Li and D. Yang, Stability for the affine Sobolev inequality and its critical points for $p\ge2$, preprint, 2026, \href{https://arxiv.org/abs/2607.06415}{arXiv:2607.06415}.
\bibitem{Fuglede} B. Fuglede, Stability in the isoperimetric problem for convex or nearly spherical domains in $\R^n$, \emph{Trans. Amer. Math. Soc.} \textbf{314} (1989), 619--638.
\bibitem{FuscoMaggiPratelli} N. Fusco, F. Maggi and A. Pratelli, The sharp quantitative isoperimetric inequality, \emph{Ann. of Math.} (2) \textbf{168} (2008), 941--980.
\bibitem{Groemer} H. Groemer, \emph{Geometric Applications of Fourier Series and Spherical Harmonics}, Encyclopedia of Mathematics and its Applications, vol. 61, Cambridge University Press, Cambridge, 1996.
\bibitem{Helgason} S. Helgason, \emph{The Radon Transform}, second edition, Progress in Mathematics, vol. 5, Birkh\"auser, Boston, 1999.
\bibitem{John} F. John, Extremum problems with inequalities as subsidiary conditions, in \emph{Studies and Essays Presented to R. Courant on His 60th Birthday}, Interscience, New York, 1948, pp. 187--204.
\bibitem{Nguyen} V. H. Nguyen, New approach to the affine P\'olya--Szeg\H{o} principle and the stability version of the affine Sobolev inequality, \emph{Adv. Math.} \textbf{302} (2016), 1080--1110, \href{https://doi.org/10.1016/j.aim.2016.08.003}{doi:10.1016/j.aim.2016.08.003}.
\bibitem{Petty} C. M. Petty, Isoperimetric problems, in \emph{Proceedings of the Conference on Convexity and Combinatorial Geometry} (Norman, Oklahoma, 1971), University of Oklahoma, Norman, 1971, pp. 26--41.
\bibitem{Schneider} R. Schneider, \emph{Convex Bodies: The Brunn--Minkowski Theory}, second expanded edition, Encyclopedia of Mathematics and its Applications, vol. 151, Cambridge University Press, Cambridge, 2014.
\bibitem{WangBV} T. Wang, The affine Sobolev--Zhang inequality on $BV(\R^n)$, \emph{Adv. Math.} \textbf{230} (2012), 2457--2473.
\bibitem{Zhang} G. Zhang, The affine Sobolev inequality, \emph{J. Differential Geom.} \textbf{53} (1999), 183--202.
\end{thebibliography}
\endgroup
\end{document}